\documentclass[10pt]{amsart}
\usepackage[margin=1.2in]{geometry}
\usepackage{amssymb,amsmath,amsthm}
\usepackage[nobysame]{amsrefs}
\usepackage[dvipsnames]{xcolor}
\usepackage[plainpages=false,colorlinks=true]{hyperref}

\hypersetup{citecolor=black,linkcolor=blue,urlcolor=blue}

\makeatletter
\IfFileExists{ot2wncyr.fd}{%
  \usepackage[OT2,T1]{fontenc}%
  \DeclareSymbolFont{cyrletters}{OT2}{wncyr}{m}{n}%
  \DeclareMathSymbol{\Sha}{\mathalpha}{cyrletters}{"58}%
}{%
  \font\sha@font=wncyr10\relax
  \DeclareRobustCommand{\Sha}{\mathord{\hbox{\sha@font X}}}%
}
\makeatother

\theoremstyle{plain}
\newtheorem{theorem}{Theorem}[section]
\newtheorem{proposition}[theorem]{Proposition}
\newtheorem{lemma}[theorem]{Lemma}
\newtheorem{corollary}[theorem]{Corollary}
\theoremstyle{definition}
\newtheorem{remark}[theorem]{Remark}

\DeclareMathOperator{\Jac}{Jac}
\DeclareMathOperator{\Hom}{Hom}
\DeclareMathOperator{\Gal}{Gal}
\DeclareMathOperator{\End}{End}
\DeclareMathOperator{\Ext}{Ext}
\DeclareMathOperator{\AGL}{AGL}
\DeclareMathOperator{\res}{res}
\DeclareMathOperator{\cores}{cores}
\DeclareMathOperator{\rk}{rk}
\DeclareMathOperator{\rank}{rank}
\DeclareMathOperator{\Tr}{Tr}
\DeclareMathOperator{\PGL}{PGL}
\DeclareMathOperator{\Aut}{Aut}
\newcommand{\F}{\mathbb{F}}
\renewcommand{\P}{\mathbb{P}}
\newcommand{\Z}{\mathbb{Z}}
\newcommand{\Q}{\mathbb{Q}}
\newcommand{\Fl}{\mathbb{F}_\ell}
\newcommand{\Fqbar}{\overline{\F}_q}
\newcommand{\calO}{\mathcal{O}}
\newcommand{\Cbar}{\overline{C}}

\begin{document}

\title[Finite subgroups of Tate--Shafarevich groups]{Arbitrary finite subgroups
of Tate--Shafarevich groups over function fields}

\author{Mridul Biswas}
\address{School of Mathematics and Statistics, University of Canterbury,
Private Bag 4800, Christchurch 8140, New Zealand}
\email{mridul.biswas@pg.canterbury.ac.nz}

\author{Brendan Creutz}
\address{School of Mathematics and Statistics, University of Canterbury,
Private Bag 4800, Christchurch 8140, New Zealand}
\email{brendan.creutz@canterbury.ac.nz}
\urladdr{https://www.math.canterbury.ac.nz/~b.creutz/Home.html}

\begin{abstract}
Let $k$ be a global function field of odd characteristic $p$, and $G$ a finite
abelian group of order prime to $p$. We show that there are infinitely many
elliptic curves over $k$ whose Tate--Shafarevich group contains a subgroup
isomorphic to $G$. More precisely, we show that if $E$ is any ordinary elliptic
curve defined over the constant field of $k$, then its base change to $k$ has
infinitely many quadratic twists with this property. This also gives examples of
elliptic surfaces over finite fields whose Brauer groups contain $G$.
\end{abstract}

\maketitle

\section{Introduction}
\label{sec:intro}

The Tate--Shafarevich groups of elliptic curves over global fields are
conjectured to be finite \cite[Sections 1 and 4]{Tate}, and Cohen--Lenstra type
heuristics due to Delaunay and subsequently refined by Bhargava, Kane, Lenstra,
Poonen and Rains predict their distribution as finite abelian groups
\cite{Delaunay2001,Delaunay2007,BKLPR2015}. One consequence of these heuristics
is that, for any fixed global field $k$ and any finite abelian group $G$, a
positive proportion of elliptic curves $E/k$, ordered by height, should have
Tate--Shafarevich groups containing a subgroup isomorphic to $G$.

Despite this prediction of abundance, to the best of our knowledge there is
currently no known example of a global field over which even the existence of
such elliptic curves has been established for arbitrary $G$. In this note we
establish existence over every global function field $k$ of odd characteristic
$p$, subject to the restriction that the order of $G$ be coprime to $p$. In
fact, for each such $G$ we construct infinitely many pairwise non-isomorphic
elliptic curves $E/k$ whose Tate--Shafarevich groups contain a subgroup
isomorphic to $G$. Our main result is the following.

\begin{theorem}\label{thm:main}
Let $k$ be a global function field of odd characteristic $p$ with constant field
$\F_q$ and let $G$ be a finite abelian group with order coprime to $p$. Let
$A/\F_q$ be an abelian variety with a simple isogeny factor that is not
supersingular (in particular, $A$ may be an ordinary elliptic curve). There are
infinitely many quadratic twists $A'$ of the abelian variety $A \times_{\F_q} k$
over $k$ such that $\Sha(A')$ contains a subgroup isomorphic to $G$.
\end{theorem}

Combining with the result of Artin and Tate that the Brauer group of an elliptic
surface over a finite field is isomorphic to the Tate-Shafarevich group of its
generic fiber \cite[Theorem 3.1]{Tate}, we obtain the following.

\begin{corollary}
Let $\F_q$ be a finite field of odd characteristic $p$ and let $G$ be a finite
abelian group of order coprime to $p$. For any smooth projective geometrically
integral curve $C/\F_q$, there are infinitely many isotrivial elliptic surfaces
$X \to C$ whose Brauer groups contain a subgroup isomorphic to $G$.
\end{corollary}

\subsection*{Commentary on prior work}
There is a considerable literature on the problem of constructing large
Tate--Shafarevich groups, beginning with the work of Cassels \cite{Cassels1964},
who showed that the $3$-torsion in the Tate--Shafarevich groups of elliptic
curves over $\mathbb{Q}$ can be arbitrarily large. Subsequent work of B\"olling,
Kramer, Fisher and Matsuno \cite{Boelling1975,Kramer1983,Fisher2001,Matsuno2007}
established analogous results for the primes $\ell \in \{2,3,5,7,13\}$. These
constructions exploit the existence of rational $\ell$-isogenies, and the primes
for which such unboundedness results are known over $\mathbb{Q}$ are precisely
those for which $X_0(\ell)$ has genus zero. Beyond these, constructions for
larger $\ell$ have typically required higher degree number fields or
higher-dimensional abelian varieties. The existence of elements of order $\ell$
in Tate-Shafarevich groups of elliptic curves over $\Q$ for infinitely many
primes $\ell$ remains an open question.

For elliptic curves, Kloosterman \cite{Kloosterman2005} extended the methods to
arbitrary primes $\ell$ by allowing the ground field to vary, obtaining
arbitrarily large $\ell$-torsion in Tate--Shafarevich groups over number fields
of degree depending on $\ell$. More recently, Bhargava, Klagsbrun, Lemke Oliver
and Shnidman \cite{BKLOS2021} obtained density results for $\ell$-torsion in
quadratic twist families, again over number fields of degree depending on
$\ell$. Using period-index obstructions, Clark, Clark and Sharif, and Creutz
\cite{Clark2005,ClarkSharif2010,Creutz2011} showed that any fixed abelian
variety over a number field will attain Tate--Shafarevich groups of arbitrary
exponent after base change to extension fields. Matsuno \cite{Matsuno2009}
showed that every group $G$ of exponent $n$ occurs inside the Tate-Shafarevich
group of an elliptic curve over a number field of degree $n$. Shnidman and Weiss
\cite{ShnidmanWeiss} used $\ell$-isogeny techniques to construct examples of
geometrically simple abelian varieties with $\Sha(A/\Q)[\ell] \ne 0$ for
arbitrary primes $\ell$, but with the dimension of $A$ depending on $\ell$. This
was extended by Flynn and Shnidman \cite{FlynnShnidman} to obtain examples with
$\Sha(A)[\ell]$ arbitrarily large.

Over global function fields, the Birch and Swinnerton-Dyer conjecture is known
for isotrivial elliptic curves \cite{Tate,Mil} and more generally for those
associated to surfaces dominated by products of curves \cite[Lecture 3]{UlmPC}.
In such cases Griffon and Ulmer \cite{GriffonUlmer} and Griffon and de Wit
\cite{GriffonDeWit} used explicit computations of $L$-functions to construct
families of elliptic curves with large Tate--Shafarevich groups, including
examples with large $p$-torsion subgroup and examples with large
prime-to-$p$-torsion subgroup. While these results concern only the orders of
the Tate--Shafarevich groups, progress towards understanding their structure has
been made by Feng, Landesman and Rains \cite{FengLandesmanRains}, who
established the conjectural distributions of Selmer and Tate--Shafarevich groups
in a large constant field limit, and by Ellenberg and Landesman
\cite{EllenbergLandesman}, who obtained analogous results for Selmer groups in
quadratic twist families.

The distinguishing feature of Theorem~\ref{thm:main} is thus that both the
global field $k$ and the finite abelian subgroup $G$ of the Tate--Shafarevich
group can be prescribed independently.

\subsection*{Outline of the proof}

Our construction is a variant of the method used by Tate and Shafarevich
\cite{ShafarevichTate1967} to construct elliptic curves of large rank (see
Remark~\ref{rem:rank}). Building on the work of Milne \cite{Mil}, the problem of
constructing large Tate--Shafarevich groups for a constant abelian variety $A$
over a function field $\F_q(C)$ amounts to making $\Hom_{\F_q}(J[n],A[n])$ large
while controlling $\Hom_{\F_q}(J,A)$, where $J$ is the Jacobian of $C$. The
latter group vanishes if $A$ is ordinary and $J$ is supersingular, in which case
\[
\Sha(A/\F_q(C))[n]\simeq\Hom_{\F_q}(J[n],A[n]).
\]
If, in addition, $C$ admits a degree two map to $\P^1_{\F_q}$, this translates
into a statement about the Tate--Shafarevich group of the corresponding
quadratic twist of $A$ over $\F_q(t)$. The analogous result over arbitrary
global function fields can be deduced quite easily from this.

The problem is thus reduced to constructing supersingular hyperelliptic curves
over $\F_q$ with sufficiently many homomorphisms from the torsion of their
Jacobians to that of $A$. To this end we consider the family of curves
$C_N\colon y^2=t^{q^N}-t$, instances of which were studied by
Roquette~\cite{Roq} and Katz \cite{Ka81} and which were subsequently used by
Griffon and Ulmer \cite{GriffonUlmer} in their construction of elliptic curves
with large Tate--Shafarevich groups. For our purposes we require an integral
description of the Tate modules of their Jacobians as Frobenius modules, which
we obtain using the automorphisms of these curves (Theorem~\ref{thm:TJN}). This
allows us to choose $N$ so as to make $\Hom_{\F_q}(J_N[n],A[n])$ contain free
$\Z/n\Z$-modules of arbitrarily large rank for any $n$ prime to $p$.

\subsection*{Notation}

Throughout, $p$ is a prime, $q=p^f$, $\ell\ne p$ is a prime, and
$G_{\F_q}=\Gal(\Fqbar/\F_q)$. Curves are assumed to be smooth, projective and
geometrically integral. For a curve $C/k$, we write $k(C)$ for its function
field and $\Jac(C)$ for its Jacobian. For a field extension $L/k$ and a variety
$X/k$, we write $X_L$ for its base change to $L$.

For commutative group schemes $A$ and $B$ over a field $k$, we write
$\Hom_k(A,B)$ for the group of homomorphisms defined over $k$. For an abelian
variety $A$, we write $A[n]$ for the kernel of multiplication by $n$ and $T_\ell
A := \varprojlim A[\ell^n]$ for its $\ell$-adic Tate module. When $A$ is defined
over $\F_q$ and $p\nmid n$, we identify $A[n]$ with the corresponding
$G_{\F_q}$-module $A[n](\Fqbar)$. We write $F$ for the $q$-power Frobenius
endomorphism, using a subscript to indicate the abelian variety when necessary.
For an elliptic curve $E/\F_q$, we write $a_E=q+1-\#E(\F_q)$ for its trace of
Frobenius.

For an abelian variety $A$ over a global field $k$, we
write
\[
\Sha(A/k)=\ker\left(H^1(k,A)\longrightarrow
\prod_v H^1(k_v,A)\right)
\]
for its Tate--Shafarevich group, where $v$ ranges over
the places of $k$. We abbreviate this to $\Sha(A)$ when
the ground field is understood.

\subsection*{Acknowledgements}
M.B. was supported by a University of Canterbury Doctoral Scholarship. B.C. was
supported in part by the Marsden Fund administered by Royal Society | Te
Ap\={a}rangi. The authors would like to thank Felipe Voloch for helpful
conversations, in particular for suggesting Lemma~\ref{lem:km}.

\subsection*{Use of AI}
The overall strategy of the proof was developed by the authors without AI
assistance. GPT-5.6 Sol was used to search for a family of hyperelliptic curves
suited to this strategy and suggested the family $C_N$ used in
Section~\ref{sec:roquette}. Subsequent interactions with GPT-5.6 and GPT-6
assisted in determining the integral structure of the Tate modules of their
Jacobians and in identifying related arguments in the literature. The authors
take full responsibility for the mathematical content of the paper and the
attribution of prior work.

\section{Tate-Shafarevich groups of constant abelian varieties}
\label{sec:constant}

The following theorem is a consequence of Milne's description of the
Tate--Shafarevich groups of constant abelian varieties in terms of extensions of
abelian varieties \cite{Mil}. The special case in which $C$ and $A$ are elliptic
curves and $p\nmid n$ is stated in \cite[Corollary 3.6]{CV}, where it is proved
by relating the middle term of the exact sequence below to the $n$-Selmer group
of $A/K$.

\begin{theorem}\label{thm:descent}
Let $C/\F_q$ be a curve with Jacobian $J$ and function field $K=\F_q(C)$, let
$A/\F_q$ be an abelian variety, and let $n\geq 1$. There is an exact sequence
\[
0\to\Hom_{\F_q}(J,A)/n\xrightarrow{\ r_n\ }
\Hom_{\F_q}(J[n],A[n])\to\Sha(A/K)[n]\to0,
\]
where $r_n$ is induced by restriction to $n$-torsion.
\end{theorem}

\begin{proof}
We work in the category of commutative group schemes over $\F_q$, viewed as fppf
sheaves. By \cite[\S2, Corollary 3 and \S3, Lemma 1]{Mil} there is a canonical
isomorphism
\[
\Ext^1_{\F_q}(J,A)\simeq H^1(C,A)\simeq\Sha(A/K).
\]
Applying $\Hom_{\F_q}(-,A)$ to the exact sequence
\[
0\to J[n]\to J\xrightarrow{n}J\to0
\]
gives an exact sequence
\[
\Hom_{\F_q}(J,A)\xrightarrow{n}
\Hom_{\F_q}(J,A)\to
\Hom_{\F_q}(J[n],A)\to
\Ext^1_{\F_q}(J,A)\xrightarrow{n}
\Ext^1_{\F_q}(J,A).
\]
Since $\Hom_{\F_q}(J[n],A)=\Hom_{\F_q}(J[n],A[n])$, the theorem follows.
\end{proof}

\begin{corollary}\label{not isogeny factor}
Under the hypotheses of Theorem~\ref{thm:descent}, if $\Hom_{\F_q}(J,A)=0$, then
\[
\Sha(A/K)[n]\simeq\Hom_{\F_q}(J[n],A[n]).
\]
\end{corollary}

\section{Quadratic twists and change of the base field}
\label{sec:twists}

Restriction and corestriction for abelian varieties over global fields preserve
Tate--Shafarevich groups. For a finite separable extension $L/F$ we have
$\cores\circ\res=[L:F]$, and if $L/F$ is quadratic with
$\Gal(L/F)=\langle\sigma\rangle$, then also $\res\circ\cores=1+\sigma$.

\begin{lemma}\label{prop:twist}
Let $K/F$ be a separable quadratic extension of global fields,
let $A/F$ be an abelian variety and let $A'/F$ be its quadratic
twist along $K/F$. If $\Sha(A/F)=0$, then $\Sha(A'/F)$ contains a subgroup
isomorphic to $2\Sha(A/K)$.
\end{lemma}

\begin{proof}
Suppose $\sigma$ generates $\Gal(K/F)$. Since $\Sha(A/F)=0$,
we have $1+\sigma=\res\circ\cores=0$ on $\Sha(A/K)$.
Twisting changes the action of $\sigma$ by a sign, so
$\sigma$ acts trivially on $\Sha(A'/K)\simeq\Sha(A/K)$.
Thus $\res\circ\cores=2$ on $\Sha(A'/K)$, and restriction
maps
\[
\cores(\Sha(A'/K))\subseteq\Sha(A'/F)
\]
onto $2\Sha(A'/K)$.

Since the $n$-torsion in a Tate--Shafarevich group is finite
for every $n$, its $\ell$-primary components are direct sums
of finite abelian $\ell$-groups and finitely many copies of
$\Q_\ell/\Z_\ell$. Every quotient of such a group is
isomorphic to a subgroup, and the result follows.
\end{proof}

\begin{lemma}\label{lem:km}
Let $k$ be a global function field with constant field $\F_q$
and let $n\geq 1$. There exists a separable $\F_q$-embedding
$\phi\colon\F_q(t)\hookrightarrow k$ of odd degree such that,
for every abelian variety $A/\F_q(t)$, restriction induces
an injection $\Sha(A/\F_q(t))[n]\hookrightarrow
\Sha(A\otimes_\phi k/k)[n].$
\end{lemma}

\begin{proof}
Write $k=\F_q(C)$ for a curve $C/\F_q$ of genus $g$.
Choose a sufficiently large integer $m$ coprime to $2pn$.
By the Weil bounds, $C$ has a closed point $P$ of degree $m$,
and for $m>g$ Riemann--Roch ensures that there is a nonconstant
function $s\in L(P)$. Since $P$ is a prime divisor, the pole
divisor of $s$ is exactly $P$. Thus the embedding
$\phi\colon\F_q(t)\hookrightarrow k$ defined by $t\mapsto s$
has degree $m$ and is separable. The kernel of restriction is killed by
$\cores\circ\res=m$ and hence has trivial intersection
with the $n$-torsion.
\end{proof}

Combining these lemmas with Theorem~\ref{thm:descent} we obtain the following.

\begin{proposition}\label{prop:twistSha}
Let $k$ be a global function field with constant field
$\F_q$, and let $n\geq1$. There exists a separable
$\F_q$-embedding $\phi\colon\F_q(t)\hookrightarrow k$
of odd degree coprime to $n$ with the following property. Let $A/\F_q$ be an abelian variety and let
$C\to\P^1_{\F_q}$ be a separable double cover with
Jacobian $J$. If $G$ is a subgroup of
\[
\Hom_{\F_q}(J[n],A[n])/r_n(\Hom_{\F_q}(J,A)),
\]
then the quadratic twist $A'/k$ associated to the
pullback of this cover along $\phi$ satisfies
$2G\hookrightarrow\Sha(A'/k)$.
\end{proposition}

\begin{proof}
Choose $\phi$ as in Lemma~\ref{lem:km}, with degree
coprime to $2n$. Put $F=\F_q(t)$ and $K=\F_q(C)$,
and let $B/F$ be the quadratic twist of $A_F$
along $K/F$.
Theorem~\ref{thm:descent} gives $\Sha(A/F)=0$ and
identifies the displayed quotient with $\Sha(A/K)[n]$.
By Lemma~\ref{prop:twist}, $\Sha(B/F)$ contains a
subgroup isomorphic to $2G$. Restriction along $\phi$
is injective on $n$-torsion, so this subgroup embeds
in $\Sha(B\otimes_\phi k/k)$, as required.
\end{proof}

\begin{remark}\label{rem:genus}
Let $A/\F_q$ be an abelian variety and let $A'/k$ be a
quadratic twist of $A_k$ corresponding to a quadratic
extension $K/k$ with $K=\F_q(C)$. Let $J=\Jac(C)$.
For any odd prime $\ell\ne p$, restriction induces an injection
$\Sha(A'/k)[\ell]\hookrightarrow\Sha(A/K)[\ell]$.
By Theorem~\ref{thm:descent} we therefore have
\[
\dim_{\Fl}\Sha(A'/k)[\ell]
\leq \dim_{\Fl}\Hom_{\F_q}(J[\ell],A[\ell])
\leq 4\dim J\dim A.
\]
Thus, for fixed $A$, obtaining arbitrarily large
$\ell$-ranks of Tate--Shafarevich groups by quadratic
twisting requires curves $C$ of unbounded genus.
\end{remark}

\begin{remark}
Clark \cite[\S5, Conjecture~1]{Clark} conjectured that over
every global field there exists a genus one curve violating
the Hasse principle, or equivalently an elliptic curve with
nontrivial Tate--Shafarevich group. The number field case was
established by Wu \cite[Theorem~1.1]{Wu}. The function field
case follows from Proposition~\ref{prop:twistSha} using
elliptic curves as the auxiliary curves $C$.

Indeed, by \cite[Theorem~4.1]{Wa}, over any finite field
$\F_q$ there exist elliptic curves $E_0$ and $E_1$ whose
traces of Frobenius differ by an odd prime $\ell\ne p$.
Since their traces differ, the curves are not isogenous
over $\F_q$, so $\Hom_{\F_q}(E_1,E_0)=0$. On the other
hand, Frobenius has the same characteristic polynomial
on $E_0[\ell]$ and $E_1[\ell]$, so
$\Hom_{\F_q}(E_1[\ell],E_0[\ell])\ne 0$.
Applying Proposition~\ref{prop:twistSha} with $A=E_0$
and the degree two map $E_1\to\P^1$ given by the
$x$-coordinate, we obtain an elliptic curve with
nontrivial Tate--Shafarevich group over any global
function field with constant field $\F_q$.
\end{remark}

\section{Integral decompositions of Tate modules via automorphisms}

Decompositions of curve cohomology into character spaces,
together with the action of Frobenius on these spaces,
are used in Katz \cite[\S II]{Ka81} and
Griffon--Ulmer \cite[\S5]{GriffonUlmer}.
Here we record the integral form of this method needed
for our application to torsion.

Let $C/\F_q$ be a curve of genus greater than one with Jacobian $J$. We describe
how the geometric automorphism group $\Aut(\Cbar)$ of $C$ can be used to
decompose the $\ell$-adic Tate module $T:= T_\ell J$ as an integral Frobenius
module after extending scalars to an unramified extension of $\Z_\ell$.

Let $U$ be a $G_{\F_q}$-stable abelian subgroup of $\Aut(\Cbar)$ of order prime
to $\ell$, and let $B$ be a $G_{\F_q}$-stable subgroup of the normalizer of $U$
in $\Aut(\Cbar)$. Let $F \in \End(J)$ denote the $q$-power Frobenius
endomorphism. Since $\ell \ne p$, $F$ acts invertibly on $T$. Its action by
conjugation on $B$ is given by $\varphi(b) = FbF^{-1}$. Thus the actions of $B$
and $F$ on $T$ define a representation of $\Gamma := B \rtimes \langle F
\rangle$.

Since $|U|$ is coprime to $\ell$, there is an unramified extension
$\calO/\Z_\ell$ containing the values of all characters of $U$. Standard
representation theory gives a decomposition of the $\calO$-module $T
\otimes_{\Z_\ell} \calO$ into character spaces. Specifically, since $|U|$ is a
unit in $\calO$, the elements
\[
  e_\psi = \frac{1}{|U|} \sum_{v \in U}\psi(v)^{-1}v
\]
with $\psi$ in the character group $\hat{U}$ are mutually orthogonal idempotents
in $\calO[U]$. With $T_\psi = e_\psi(T \otimes \calO)$ we obtain
\begin{equation}\label{eq:TO}
  T \otimes_{\Z_\ell} \calO \simeq \bigoplus_{\psi \in \hat{U}} T_\psi\,.
\end{equation}
The action of $\Gamma$ on $\hat U$ is given by
$(g\psi)(v)=\psi(g^{-1}vg)$. The action on $T\otimes\calO$
permutes the character spaces according to
$gT_\psi=T_{g\psi}$. In particular, if $\psi \in \hat{U}$ has an $F$-orbit of length $d_\psi$, then
\begin{equation}\label{eq:Vpsi}
  V_\psi := T_\psi \oplus FT_\psi \oplus \cdots \oplus F^{d_\psi-1}T_\psi
\end{equation}
is an $F$-stable direct summand of $T \otimes_{\Z_\ell} \calO$. Thus we have a
decomposition into $\calO[F]$-modules
\begin{equation}\label{eq:TO2}
T\otimes_{\Z_\ell}\calO\simeq\bigoplus_{\psi\in S}V_\psi,
\end{equation}
where $S$ is a set of representatives for the $F$-orbits
in $\hat U$.

The following gives a condition for all of the nontrivial character spaces to have rank $1$.
\begin{lemma}\label{lem:rank1}
  Suppose $|U| = 2g(C) - 2g(C/U) + 1$ and $B$ acts transitively on the nontrivial elements of $U$. Then for all $1 \ne \psi \in \hat{U}$ we have $\rank_\calO T_\psi = 1$.
\end{lemma}

\begin{proof}
  The transitive action of $B$ on the nontrivial elements of $U$ implies a transitive action on the nontrivial characters. This action also permutes the corresponding character spaces, so they must all have the same rank. The trivial character space identifies with the Tate module of the Jacobian of $C/U$, which has rank $2g(C/U)$. The number of nontrivial characters is assumed to be $\rank T_\ell J - 2g(C/U)$, so their ranks must all be $1$.
\end{proof}

When the character spaces have rank $1$, the following lemmas describe these
$F$-stable summands and give relations among their defining scalars.
\begin{lemma}\label{lem:beta}
  Suppose $\psi \in \hat{U}$ is such that $\rank_\calO T_\psi = 1$. Then $F^{d_\psi}$ acts on $T_\psi$ by a scalar $\beta_\psi \in \calO^\times$ and there is an isomorphism of $\calO[X]$-modules $V_\psi \simeq \calO[X]/(X^{d_\psi} - \beta_\psi)$ where $X$ acts on $V_\psi$ as $F$.
\end{lemma}

\begin{proof}
Write $d = d_\psi$. Since $T_\psi$ is free of rank $1$ and $F^d$ acts invertibly
on it, this action is given by some scalar $\beta_\psi \in \calO^\times$. If $e$
is a generator for $T_\psi$, then $e,F(e),\dots,F^{d-1}(e)$ is a $\calO$-basis
for $V_\psi$ and $F^d(e) = \beta_\psi e$. The map $f(X) \mapsto f(F)e$ therefore
defines an isomorphism $\calO[X]/(X^d - \beta_\psi) \simeq V_\psi$.
\end{proof}

The Weil pairing relates the scalars corresponding to inverse characters as follows.
\begin{lemma}\label{lem:wp}
  Suppose $\psi \in \hat{U}$ is such that $\rank_\calO T_\psi = 1$. Then $\rank_\calO T_{\psi^{-1}} = 1$ and their corresponding scalars satisfy $\beta_\psi \beta_{\psi^{-1}} = q^{d_{\psi}}$.
\end{lemma}

\begin{proof}
  The canonical principal polarization of $J$ induces a perfect alternating pairing
  \[
    \langle \,,\,\rangle : T \times T \to \Z_{\ell}(1)\,
  \]
  which extends to a perfect $\calO$-bilinear pairing on $T \otimes_{\Z_\ell}\calO$ taking values in $\calO(1)$. Since each automorphism of $C$ preserves the principal polarization, for $x \in T_\psi$, $y \in T_{\psi'}$ and $v \in U$ we have
  \[
    \langle x,y \rangle = \langle v x, vy\rangle = \psi(v)\psi'(v) \langle x,y \rangle = (\psi\psi')(v)\langle x,y \rangle\,.
  \]
  Hence $T_\psi$ and $T_{\psi'}$ are orthogonal unless $\psi' = \psi^{-1}$. By the decomposition~\eqref{eq:TO} and the perfectness of the pairing we obtain a perfect pairing $T_\psi \times T_{\psi^{-1}} \to \calO(1)\,.$ In particular, these character spaces have the same rank.

  Since inversion commutes with the action of $F$ on $\hat{U}$, we have $d_\psi = d_{\psi^{-1}}$. Writing $d = d_\psi$ and using that Frobenius scales the pairing by $q$ we obtain
  \[
    q^d \langle x,y\rangle = \langle F^dx , F^d y \rangle = \langle \beta_\psi x,\beta_{\psi^{-1}}y\rangle = \beta_\psi\beta_{\psi^{-1}}\langle x,y \rangle\,
  \]
  for all $x \in T_\psi$ and $y \in T_{\psi^{-1}}$. It follows that $\beta_{\psi}\beta_{\psi^{-1}} = q^d$.
\end{proof}

When $C$ is hyperelliptic and $B$ contains the hyperelliptic involution, the
scalars corresponding to characters in a $B$-orbit can be related as follows.

\begin{lemma}\label{lem:bpsi}
  Suppose $C$ is hyperelliptic and that the hyperelliptic involution $\iota$ lies in $B$. Let $b \in B$ and $\psi \in \hat{U}$ such that $\rank_\calO T_\psi = 1$. Suppose $d$ is a positive multiple of $d_\psi$ such that the image of $b$ in $B/\langle \iota \rangle$ is fixed by $\varphi^d$. Then $d_{b\psi}$ divides $d$ and
  \[
    \beta_{b\psi}^{d/d_{b\psi}} = \epsilon_d(b)\beta_\psi^{d/d_\psi}\,,\quad \text{ where } \epsilon_d(b) = \begin{cases} 1 &\text{if } \varphi^d(b) = b\,, \\ -1 & \text{if }\varphi^d(b) = \iota b\,. \end{cases}
  \]
\end{lemma}

\begin{proof}
By assumption $\varphi^d(b) = \iota^e b$ for some $e \in \{0,1\}$. Let $\alpha =
\beta_\psi^{d/d_\psi} \in\calO^\times$. For $x\in T_\psi$,
\[
   F^d(bx) =\varphi^d(b)F^d(x) =\iota^e b(\alpha x) =(-1)^e\alpha\,bx.
\]
The last equality uses the fact that the hyperelliptic involution acts as $-1$
on the Jacobian. Since $bT_\psi = T_{b\psi}$, it follows that $T_{b\psi}$ is
$F^d$-stable and hence that $d_{b\psi}$ divides $d$. Moreover, $F^d$ acts on
$T_{b\psi}$ by multiplication by $(-1)^e\alpha$ which gives the desired
relation.
\end{proof}

\section{The Roquette curves}
\label{sec:roquette}

Let $q=p^f$ be an odd prime power and $Q=q^N$ with $Q>3$. We now apply the
results above to the hyperelliptic curves $C_N\colon y^2=x^Q-x$.

The case $Q=p$ was studied by Roquette \cite{Roq} in connection with
automorphism groups of curves in positive characteristic, and these curves are
sometimes referred to as Roquette curves. They belong to the more general family
of Artin--Schreier curves $y^m=x^Q-x$, whose cohomology and Frobenius action
were studied by Katz \cite[Corollary 2.2]{Ka81} in the case $Q=p$. Griffon and
Ulmer \cite[Section 5.3]{GriffonUlmer} extended this computation to arbitrary
powers $Q$ of $p$ and used these curves in their construction of elliptic curves
with large Tate--Shafarevich groups.

The main result of this section is the following description of the integral
Tate modules of their Jacobians as Frobenius modules.
\begin{theorem}\label{thm:TJN}
Let $\ell$ be a prime different from $p$ and let
$\calO=\Z_\ell[\mu_p]$. For each $d\mid N$, let
$\chi_{q^d}$ denote the quadratic character of
$\F_{q^d}^\times$ and let
\[
a_d^\pm=\frac{1}{d}\#
\left\{u\in\F_{q^d}^\times:
[\F_q(u):\F_q]=d,\quad \chi_{q^d}(u)=\pm1\right\}
\]
be the number of Galois orbits of elements of degree $d$
over $\F_q$ on which the quadratic character takes the
given sign. Then there exists $\gamma\in\calO^\times$
satisfying $\gamma^2=\chi_q(-1)q$, and the Tate module
of $J_N=\Jac(C_N)$ decomposes as
\[
T_\ell J_N\otimes_{\Z_\ell}\calO
\simeq
\bigoplus_{d\mid N}
\left(
\left(\frac{\calO[X]}{(X^d-\gamma^d)}\right)^{a_d^+}
\oplus
\left(\frac{\calO[X]}{(X^d+\gamma^d)}\right)^{a_d^-}
\right),
\]
where $X$ acts as the $q$-power Frobenius.
\end{theorem}
\begin{remark}
  The element $\gamma$ is only determined up to sign, but changing this only serves to permute the summands appearing in the theorem because $a_d^+ = a_d^-$ when $d$ is odd.
\end{remark}

Before giving the proof, we record two corollaries. The first is well known
(see, for example, \cite[Section 8.4]{PriesUlmer}).

\begin{corollary}\label{cor:supersing}
The Jacobian $J_N$ is supersingular.
\end{corollary}

\begin{proof}
By Theorem~\ref{thm:TJN}, every eigenvalue of Frobenius
on $T_\ell J_N$ is the product of $\gamma$ and a root
of unity. Since $\gamma^2=\chi_q(-1)q$, all slopes of
the Newton polygon of $J_N$ are $1/2$.
\end{proof}

\begin{corollary}\label{cor:MN}
Suppose $N$ is even. Then $T_\ell J_N\otimes_{\Z_\ell}\calO$
contains a direct summand isomorphic to
\[
\left(\frac{\calO[X]}{(X^N-q^{N/2})}\right)^{M_N},
\]
where $M_N=\min\{a_N^+,a_N^-\}$ satisfies $M_N=\frac{q^N}{2N}
+O\left(\frac{q^{N/2}}{N}\right).$
\end{corollary}

\begin{proof}
Since $\gamma^2=\chi_q(-1)q$ and $N$ is even, we have
$\gamma^N=\pm q^{N/2}$. The first assertion therefore
follows from Theorem~\ref{thm:TJN}.

The quadratic character of $\F_{q^N}^\times$ takes each
sign on exactly half of its elements, and only
$O(q^{N/2})$ elements of $\F_{q^N}$ lie in proper subfields.
Thus there are $q^N/2+O(q^{N/2})$ elements of degree $N$
over $\F_q$ with each sign. Dividing by $N$ gives the
desired estimate.
\end{proof}

\subsection{The automorphism group of \texorpdfstring{$C_N$}{C N}}
We first recall the structure of the geometric automorphism
group of $C_N$ (see \cite[Section 4]{Roq} for the case
$Q=p$ and \cite[Theorem 12.11]{HKT2008} for the general case).
The branch locus of the double cover $C_N\to\P^1$ is
$\P^1(\F_Q)$, and the geometric automorphism group sits in
a central extension
\[
1\longrightarrow\langle\iota\rangle
\longrightarrow\Aut(\Cbar_N)
\longrightarrow\PGL_2(\F_Q)
\longrightarrow1,
\]
where $\iota$ is the hyperelliptic involution.

For our purposes it suffices to consider the stabilizer
$B$ of the unique point above $\infty$. This is the inverse
image of the affine group $\AGL_1(\F_Q)$ and has the form
\[
B=U\rtimes\mu_{2(Q-1)},\qquad U=(\F_Q,+),
\]
as described in \cite[Section 5.3]{GriffonUlmer}. Here $v \in U = \F_Q$ acts by the translation
\[
  \tau_v : (x,y) \mapsto (x+v,y)
\]
and $s \in \mu_{2(Q-1)}$ acts by
\[
  (x,y) \mapsto (s^2x,sy)\,.
\]
Note that the hyperelliptic involution $\iota=(0,-1)$ lies in $B$.

Choose a primitive $p$-th root of unity
$\zeta\in\calO^\times$. For each $u\in\F_Q$ define a
character $\psi_u$ of $U$ by
\[
\psi_u(v)=\zeta^{\Tr_{\F_Q/\F_p}(uv)}.
\]
The nondegeneracy of the trace pairing ensures that
$u\mapsto\psi_u$ defines an isomorphism
$\F_Q\simeq\hat U$ of abelian groups. Since $F\tau_v F^{-1}=\tau_{v^q}$, the action of $F$
on $\hat U$ is given by
\[
(F\psi_u)(v)
=\psi_u(v^{q^{N-1}})
=\psi_{u^q}(v),
\]
where the last equality follows from the invariance of
the trace under Frobenius. In particular, the length
of the $F$-orbit of $\psi_u$ is
$d_{\psi_u}=[\F_q(u):\F_q]$.

The following lemma shows that $B$ acts transitively on the nontrivial
characters in $\hat{U}$.

\begin{lemma}\label{lem:BUhat}
Let $u \in \F_Q^\times$ and let $d = [\F_q(u): \F_q]$. There exists $s \in
\mu_{2(Q-1)}$ with $s^2 = u^{-1} \in \F_Q^\times = \mu_{Q-1}$. For the element
$b = (0,s) \in B$ we have

\begin{enumerate}
  \item $b\psi_1 = \psi_u$, and
  \item $\varphi^{d}(b) = \chi_{q^d}(u) b$.
\end{enumerate}

\end{lemma}

\begin{proof}
For $b = (0,s)$ and $v \in U$, we have $b^{-1}\tau_v b = \tau_{v/s^2}$. Hence
$b\psi_1 = \psi_{1/s^2} = \psi_u$, since $s^2 = u^{-1}$.
For the assertion about Frobenius, we have $\varphi^d(s) = s^{q^d} = s^{q^d-1}s
= (u^{-1})^{\frac{q^d-1}{2}}s =  \chi_{q^d}(u)s$.

\end{proof}

\begin{proof}[Proof of Theorem~\ref{thm:TJN}]

As in~\eqref{eq:TO} and~\eqref{eq:Vpsi} the characters of $U = \F_Q$ yield a
direct sum decomposition
\[
  T_\ell J_N \otimes \calO \simeq \bigoplus_{u \in \F_Q} T_{u} \simeq \bigoplus_{\omega \in \F_Q/\Gal(\F_Q/\F_q)} V_{\omega}\,,
\]
where $T_u = T_{\psi_u}$ and $V_\omega$ is the $F$-stable sum of the $T_u$ with
$u$ ranging over the Galois orbit $\omega$.

The quotient $C_N/U$ is rational, since its function field is generated by $y$.
Moreover, Lemma~\ref{lem:BUhat} shows that $B$ acts transitively on the $Q-1 =
2g(C_N)$ nontrivial characters of $U$. So Lemma~\ref{lem:rank1} gives that all
of the nontrivial character spaces have rank $1$, while $V_0 = T_0 = 0$.

For each Galois orbit $\omega$, Lemma~\ref{lem:beta} gives a scalar
$\beta_\omega \in \calO^\times$ and a $\calO[F]$-module isomorphism
\[
  V_\omega \simeq \frac{\calO[X]}{(X^{d_{\omega}} - \beta_\omega)}\,.
\]
where $d_\omega$ is the size of the orbit. For $u \in \omega$ we also write
$\beta_u = \beta_\omega$. It remains to determine the scalars $\beta_\omega$.

For any representative $u$ of an orbit $\omega$ of size $d$, we can choose $b =
(0,s)$ with $s^2 = u^{-1}$ as in Lemma~\ref{lem:BUhat}. Then $b\psi_1 =
\psi_{u}$ and $\varphi^d(b) = \chi_{q^d}(u)b$. Since $F$ acts on $T_1$ as
$\beta_1$, Lemma~\ref{lem:bpsi} gives the $F^d$ action on $T_u$ as $\beta_u =
\chi_{q^d}(u)\beta_1^d$. It follows from this and the definition of $a_d^{\pm}$
that
  \[
    T_\ell J_N \otimes_{\Z_\ell} \calO \simeq \bigoplus_{d \mid N} \left(\left(\frac{\calO[X]}{ (X^{d} - \beta_1^{d})}\right)^{a^+_d} \oplus \left(\frac{\calO[X]}{ (X^{d} + \beta_1^{d})}\right)^{a^-_d}\right) \,.\]
It only remains to show that $\beta_1^2 = \chi_q(-1)q$. This follows from
$\beta_{-1} = \chi_q(-1)\beta_1$ together with the Weil pairing information
$\beta_1\beta_{-1} = q$ from Lemma~\ref{lem:wp}.
\end{proof}

\subsection{Homomorphisms on torsion}
We now use Theorem~\ref{thm:TJN} to construct homomorphisms
from the torsion of $J_N$ to that of a given abelian variety.

\begin{theorem}\label{main proof}
Let $A/\F_q$ be an abelian variety of dimension $g$ and
let $\ell^e$ be a prime power with $\ell\ne p$.
Let $t$ denote the order of $q^{-1}F^2$ in
$\Aut(A[\ell^e])$.
For every positive integer $N$ divisible by $2t$,
\[
\Hom_{\F_q}(J_N[\ell^e],A[\ell^e])
\]
contains a free $\Z/\ell^e\Z$-module of rank
\[
2gM_N=\frac{gq^N}{N}
+O\left(\frac{gq^{N/2}}{N}\right)
\]
as a direct summand.
\end{theorem}

\begin{proof}
Let $R=\Z/\ell^e\Z$ and $S=\calO/\ell^e\calO$, where,
as above, $\calO=\Z_\ell[\mu_p]$. We identify the
$\ell^e$-torsion group schemes with their associated
Galois modules. Let $D=A[\ell^e]\otimes_R S$, viewed
as an $S[X]$-module with $X$ acting as Frobenius.

By definition of $t$, we have $F^{2t}=q^t$ on
$A[\ell^e]$. Since $2t$ divides $N$, it follows that
$F^N=q^{N/2}$. Thus $D$ is annihilated by
$X^N-q^{N/2}$, and evaluation at the class of $1$
defines an isomorphism of $S$-modules
\[
\Hom_{S[X]}(S[X]/(X^N-q^{N/2}),D)\simeq D.
\]

By Corollary~\ref{cor:MN}, $T_\ell J_N\otimes\calO$
contains a direct summand isomorphic to
$(\calO[X]/(X^N-q^{N/2}))^{M_N}$.
Reducing modulo $\ell^e$ and applying the preceding
isomorphism, we see that
\[
\Hom_{S[X]}(J_N[\ell^e]\otimes_R S,D)
\]
contains a direct summand isomorphic to $D^{M_N}$,
which is free of rank $2gM_N$ over $S$.

Since $S$ is flat over $R$, taking the kernel of
$h\mapsto Fh-hF$ commutes with extension of scalars,
giving an isomorphism
\[
\Hom_{\F_q}(J_N[\ell^e],A[\ell^e])\otimes_R S
\simeq
\Hom_{S[X]}(J_N[\ell^e]\otimes_R S,D).
\]
Extension of scalars from $R$ to $S$ preserves the
multiplicities of the invariant factors of finite
$R$-modules. It follows that
$\Hom_{\F_q}(J_N[\ell^e],A[\ell^e])$ contains a
free $R$-module of rank $2gM_N$ as a direct summand.
\end{proof}

\section{Proof of the main theorem}
\label{sec:proofs}

\begin{proof}[Proof of Theorem~\ref{thm:main}]
Let $A/\F_q$ be an abelian variety with a simple isogeny factor $A_0/\F_q$ that
is not supersingular, and let $k$ be a global function field with constant field
$\F_q$. Choose homomorphisms $i\colon A_0\to A$ and $r\colon A\to A_0$ over
$\F_q$ such that $r\circ i=[m]$ for some positive integer $m$. Let $G'$ be a
finite abelian group of order prime to $p$ such that $2mG'\simeq G$, and let $n$
be its exponent.

For each prime power $\ell^e$ exactly dividing $n$, Theorem~\ref{main proof}
yields an integer $N_\ell$ such that for all multiples $N$ of $N_\ell$ the group
$\Hom_{\F_q}(J_N[\ell^e],A_0[\ell^e])$ contains a subgroup isomorphic to the
$\ell$-primary subgroup of $G'$. Thus, for all sufficiently large common
multiples $N$ of the $N_\ell$, the group $\Hom_{\F_q}(J_N[n],A_0[n])$ contains a
subgroup isomorphic to $G'$. Since $J_N$ is supersingular by
Corollary~\ref{cor:supersing} and $A_0$ is simple and not supersingular, we have
$\Hom_{\F_q}(J_N,A_0)=0$. Composition with $i$ induces a map
\[
\Hom_{\F_q}(J_N[n],A_0[n])\longrightarrow
\frac{\Hom_{\F_q}(J_N[n],A[n])}
     {r_n(\Hom_{\F_q}(J_N,A))}
\]
whose kernel is killed by $m$. The image of $G'$ therefore has $mG'$ as a
quotient, and hence contains a subgroup isomorphic to $mG'$.
Proposition~\ref{prop:twistSha} gives a quadratic twist $A'_N/k$ of $A_k$ whose
Tate--Shafarevich group contains a subgroup isomorphic to $2mG'\simeq G$.

Use the fixed embedding $\F_q(t)\hookrightarrow k$ supplied by
Proposition~\ref{prop:twistSha} for every $N$, and let $d$ be its degree. Write
$k=\F_q(D)$, and let $D_N$ be the smooth projective curve obtained by pulling
back $C_N\to\P^1$ to $D$. Since $d$ is odd, $D_N$ is geometrically connected,
and Riemann--Hurwitz applied to the separable degree $d$ map $D_N\to C_N$ gives
\[
2g(D_N)-2\geq d(2g(C_N)-2).
\]
Thus the genera of $D_N$, and hence the degrees of the ramification divisors of
the tame double covers $D_N\to D$, are unbounded. Since $A'_N$ has bad reduction
precisely at these ramified places, the twists $A'_N$ represent infinitely many
$k$-isomorphism classes.
\end{proof}

\begin{remark}[Unbounded Mordell-Weil ranks]\label{rem:rank}
Let $A/\F_q$ be a supersingular abelian variety of dimension
$g$. For all sufficiently divisible integers $N$ we have
$F_A^N=q^{N/2}$. Arguing as in the proof of
Theorem~\ref{main proof}, but without reducing modulo $\ell^e$,
we deduce from Corollary~\ref{cor:MN} that
\[
\rk_\calO\Hom_{\calO[X]}(T_\ell J_N\otimes\calO,
T_\ell A\otimes\calO)\geq 2gM_N.
\]
By Tate's theorem~\cite{Tat66} and extension of scalars
to $\calO$, we obtain
\[
\rk_\Z\Hom_{\F_q}(J_N,A)\geq 2gM_N
=\frac{gq^N}{N}+O\left(\frac{q^{N/2}}{N}\right).
\]
Let $A'/\F_q(t)$ be the quadratic twist of $A$ corresponding
to the cover $C_N\to\P^1$. Since $A(\F_q(t))=A(\F_q)$
is finite, we have
\[
\rk_\Z A'(\F_q(t))
=\rk_\Z A(\F_q(C_N))
=\rk_\Z\Hom_{\F_q}(J_N,A).
\]
For elliptic curves this recovers the result of Tate and
Shafarevich~\cite{ShafarevichTate1967} that Mordell-Weil ranks of isotrivial
elliptic curves over $\F_q(t)$ are unbounded.

More generally, if $A$ has both supersingular and
non-supersingular isogeny factors, the two constructions
can be combined to obtain quadratic twists with
simultaneously large Mordell--Weil ranks and large
Tate--Shafarevich groups.
\end{remark}

\end{document}